\documentclass[final]{siamltex}
\usepackage[utf8]{inputenc}

\usepackage{color}
\usepackage{comment}
\usepackage{tikz}
\usepackage{graphicx} 
\usepackage{float}

\newcommand{\R}{\rm I\kern-.19emR}
\newcommand{\bQ}{\rm I\kern-.19emQ}
\newcommand{\C}{\rm I\kern-.17emC}
\newcommand{\bR}  {\R}

\newcommand{\beqo} {\begin {eqnarray*}}
\newcommand{\beq} {\begin {eqnarray}}
\newcommand{\eeqo} {\end {eqnarray*}}
\newcommand{\eeq} {\end {eqnarray}}

\newcommand{\bdefi} {\begin {definition}}
\newcommand{\edefi} {\end {definition}}
\newcommand{\bpro} {\begin {proposition}}
\newcommand{\epro} {\end {proposition}}
\newcommand{\btheo} {\begin {theorem}}
\newcommand{\etheo} {\end {theorem}}
\newcommand{\blem} {\begin {lemma}}
\newcommand{\elem} {\end {lemma}}
\newcommand{\bcor} {\begin {corollary}}
\newcommand{\ecor} {\end {corollary}}

\title {Moore-Penrose inverses of matrices that satisfy the treeangle property }

\author{Reinhard  Nabben\thanks{corresponding author, 
     	Institut für Mathematik, TU  Berlin, Strasse  des 17.  Juni 136, 10625 Berlin,  
        Germany, email: nabben@math.tu-berlin.de,  version 12.12.2026}}

\begin{document}

\maketitle

\begin{abstract}
The graph of treediagonal or acyclic matrices is a tree or a forest. The inverses of such non-singular matrices satisfy the so-called treeangel property. Conversely, the inverses of non-singular matrices that satisfies the treeangle property  are matrices that are treediagonal or acyclic. Here   we consider singular matrices with nonzero diagonal entries that satisfies the treeangle property. We establish  a  characterization of these matrices and a simple way to compute the Moore-Penrose inverse.  Moreover, we describe  the graph of the Moore-Penrose inverse.  
  \end{abstract}



\pagestyle{myheadings}
\thispagestyle{plain}

\markboth{ Reinhard  Nabben}{Moore-Penrose Inverses}

\section{Introduction}
The graph  of a tridiagonal matrix is just a simple line or a collection of lines. A generalization of tridiagonal matrices are acyclic or treediagonal matrices, i.e.  matrices whose graph is a tree or a forest. While  both type of (non-singular) matrices are sparse, the inverses  are in general dense. However, the inverses are data sparse, so that they can be described by just a few parameters. Gantmacher and Krein \cite{GK1,GK2}  established the structure of the inverse of a tridiagonal matrix and Klein \cite{Kle82}  did the same for treediagonal matrices, see \cite{Nab01}. Tridiagonal and treediagonal (acyclic) matrices  share a number of properties, e.g. the decay of the absolute values of the entries of the inverse for diagonally dominant matrices \cite{Nab99b, Nab26}. 
The study of tridiagonal matrices and their inverses was the start to consider semiseparable matrices, \cite{VanBGM05}.

Klein proved in \cite{Kle82} that  the inverses of non-singular treediagonal matrices satisfy the so-called treeangle property. Moreover, a non-singular matrix that satisfies  the treeangle property has an inverse that is treediagonal  (acyclic). Note here that  the tree-related property of the matrix and the tree-related property of the inverse  share  the same tree. 

It is shown in \cite{Nab01, Nab26b} that matrices with the treeangle property are closely related  to (generalized) ultrametric matrices 
\cite{MarMS94, NabV94, NabV95a, McDNST95, DellMM14}
and matrices of tree-structure \cite{Nab01, Nab26b} on the other hand, are related with the same tree.

Recently, there has been  interest in singular matrices that satisfy the treeangle (triangle) property  
\cite{PriS24, EncPS25, BueFPS26a, PraS26, Nab97, McDNNST98}. Among others the structure of the Moore-Penrose \cite{BenG03, CamM09, KirN13} inverse  is considered. It is established  under which conditions the Moore-Penrose inverse can have certain properties, i.e.  being also treediagonal or a certain type of matrix, like  an $M$- or $Z$-matrix.

It is  quite   clear that  the Moore-Penrose inverse of a singular matrix $C$ that satisfies the treeangle property is in general not treediagonal. In \cite{EncPS26} the graph of the Moore-Penrose is established, if the nullspace of $C$  is one-dimensional. 
Here  we can describe the graph of the Moore-Penrose inverse for arbitrary kernels. However, we assume that  all  diagonal entries of the matrix are different from zero. Moreover, we can characterize singular matrices of this type and give a form of the Moore-Penrose inverse from which one can compute it easily.

\section{Notation and Definitions}

First  we need some notations and definitions taken from \cite{Ha72}. A graph
$G = (V,E)$ of $n$ vertices is a graph with vertex set $V(G) = \{1, \ldots, n\}$, 
edges $e_{i,j} = \{i,j\} \in E(G)$ between the 
vertices ($i,j \in \{1,\ldots,n\}$).
Here we consider only undirected graphs  without self loops, i.e. $e_{i,i} \notin E(G)$. 
To distinguish between edges $\{i,j\}$ and index sets 
$\{i,j\}$, we also use the notation $(i,j)$ for an edge. 
By $N(i)$ we define the set of neighbors of vertex $i \in V(G)$, i.e. $N(i) := \{ j \in V(G) \,|\, e_{i,j} \in E(G) \}$. The {\it degree} $v_i$ or $deg(i)$ of vertex $i \in V(G)$ is $|N(i)|$, i.e.  the number of neighbors of $i$.
A {\it path} 
from vertex $i$ to vertex $j$, denoted by $P_{i,j}$, is the set of edges 
$\{\{k_1,k_2\}, \{k_2, k_3\}, \ldots, \{k_{r-1},k_r\}\}$, where $k_1 = i$ and
$k_r = j$. 
Since the paths $P_{i,j}$ and  $P_{l,m}$  are sets of edges, we use the notation $P_{i,j} \subseteq P_{l,m}$.
The path $P_{i,j}$ is a {\it cycle}, if $k_1 = i = j = k_r$, $r \geq 3$ and $k_1, \ldots, k_{r-1}$ are distinct. \\

A graph is {\it acyclic} if it has no cycles. A {\it tree} $\Gamma $ is a connected acyclic 
graph. Equivalently, a tree is a graph for which there exists a
unique path between  any two vertices $i$ and $j$. 
A {\it rooted tree}  is a tree with a prominent vertex called the {\it root}. 
In some of our   results we choose an arbitrary vertex $r \in V(\Gamma)$ and call it the root of the tree.

A vertex $t$ of a tree is called a {\it leaf}, if $t$ has only one neighbor, i.e. $v_t = 1$. All other vertices are called {\it interior vertices}. Let $r$ be the root of a rooted tree. For every vertex $i \neq r$ the {\it parent} $p(i)$ of $i$ is the unique neighbor of $i$ with $P_{p(i),r} \subseteq P_{i,r}$, and $i$ is called a {\it child} of $p(i)$. Hence every vertex $k \neq r$ has $v_k - 1$ children and the root $r$ has $v_r$ children.\\

The numbering of the vertices of the tree has no impact on our 
results. However, for convenience,  
we number the vertices of the trees in the following way. 
We start with an 
arbitrary vertex which is then labeled with $1$. 
We then proceed 
recursively by a depth-first 
search or numbering (dfs), see \cite{AHU}. In  other words we label the vertices recursively branch by branch. In particular, if $\Gamma$ is rooted at $1$, then $p(i) < i$ for all $i \in \{2,\ldots,n\}$. 
A {\it branch} starting at vertex $i$ of the  tree $\Gamma$  is the connected subgraph of $\Gamma$ including vertex $i$ obtained by deleting the edge $e_{p(i),i}$.

The {\it graph} ${\bf{G}}(A)$ 
of an $n\times n$ matrix $A = [a_{i,j}]$ is the undirected graph
consisting of $n$ vertices $\{1,\ldots,n\}$ such that there is an edge $e_{i,j}$ between
vertex $i$ and vertex $j$ if and only if $a_{i,j} \neq 0 $ or $a_{j,i} \neq 0 $. We exclude edges  $e_{i,i}$. A matrix $A$ is called {\it treediagonal} or {\it acyclic} if its graph ${\bf G}(A)$ is a forest, i.e. a collection of trees. Note that treediagonal or acyclic matrices can be reducible.

\section{Matrices with treeangle property} 
 
Klein \cite{Kle82} introduced the class of matrices that satisfies the treeangle property.

\begin{definition}
An $n \times n$  matrix  $C = [c_{i,j}],$ satisfies the  {\it treeangle property} with respect to  a given tree $\Gamma$ if all diagonal entries $c_{i,i}$ are different from zero for interior vertices $i$ of $\Gamma$, and if for every $i,j,k \in V(\Gamma)$ with $P_{i,k} \subseteq P_{i,j}$ it holds 
\beq \label{K:treeangle}
 c_{i,j}c_{k,k} = c_{i,k}c_{k,j}.
\eeq
\end{definition}

We will assume additional to definition above, that all diagonal entries are different from zero. Then  we often use the equation
\beq \label{N:treeangle}
 c_{i,j}= c_{i,k}c_{k,k}^{-1}c_{k,j}
\eeq
instead of (\ref{K:treeangle}).

With this  assumption Klein's results can be summarized as

\begin{theorem} \label{theo:main17}
  Let $\Gamma$ be a tree  and let $A = [a_{i,j}] \in \bR^{n,n}$ be a non-singular matrix. If $A$ is treediagonal  with  graph ${\bf{G}}(A) = \Gamma$  and if all diagonal entries of   $C = A^{-1}$ are different from zero, then $C$ satisfies the treeangle property with respect  to $\Gamma$. 
 Conversely,  if $A^{-1}  = C $  satisfies the  treeangle
property with respect to $\Gamma$ with  non-singular diagonal entries $C_{i,i}$ then $C^{-1}   = A $ is treediagonal with respect to $\Gamma$, i.e. 
$C^{-1} = A $ is acyclic.
 \end{theorem} 

Klein \cite{Kle82} also gave a formula  for the determinant of a matrix with treeangle property.

Let $d_{i,j} = c_{i,i}c_{j,j} - c_{i,j}c_{j,i} $, then it holds
\beq \label{eq:det-Klein1}
 \det(C) = \prod_{\{i,j\} \in E(\Gamma)} d_{i,j}
 \cdot \prod_{k=1}^{n} c_{k,k}^{1-v_k}.
\eeq

 A  formula for the inverse of a non-singular matrix $C$   with treeangle property ($c_{i,i} \neq 0$ for all interior
vertices)  is also established in \cite{Kle82}. 

The entries of $C^{-1}$  are given by
\begin{equation} \label{formula-inv}
(C^{-1})_{ij} = \left\{ \begin{array}{ll}
-\frac{c_{ij}}{d_{ij}} & i \neq j, (i,j) \in E,\\
\frac{c_{kk}}{d_{ij}} & i = j, deg(i) = 1, (i,k) \in E,\\
\frac{1}{c_{ii}}( 1 + \sum_{k \in N(i)} \frac{c_{ik}c_{ki}}{d_{ik}} & i = j, deg(i) \geq 2,\\
0 &  otherwise.
\end{array} \right.
\end{equation}

\section{Singular matrices with treeangle property}
We  start by characterizing   the non-singularity or singularity of a matrix  $C$ that satisfies the treeangle property. From (\ref{eq:det-Klein1}) we obtain that   
$C$ is singular if and only if $d_{i,j} = 0$ for at least one edge $\{i,j\} \in E(\Gamma)$, i.e. 
\beq \label{eq:dsing}
  d_{i,j} =   c_{i,i}c_{j,j} - c_{i,j}c_{j,i} = 0. 
  \eeq

However, with the additional assumption that all  diagonal entries are different  from zero, one can get another useful characterization of  non-singular (singular)  matrices with treeangle property.

\begin{theorem} \label{theo:gleich}
 Let $C$ be a matrix that satisfies the treeangle property with respect  to a tree $\Gamma$. Assume that the diagonal entries of $C$  are not zero. Then $C$ is singular if and only if $C$ has two rows and columns such that one row is a multiple of the other row, and the related  column  is a multiple of the other column.
 \end{theorem}
 \begin{proof}
 Obviously, we just have to prove one implication. So assume that $C$ is singular. 
 Since  we assume  that  the diagonal entries are different from zero, $C$ has no zero column or zero row.
 Then we know  from above that there is an edge denoted by $\{v-1,v\}$ in $\Gamma$ such that
 \beq \label{eq:detequal}
 c_{v,v}c_{v-1,v-1} - c_{v,v-1}c_{v-1,v} = 0.
  \eeq
 Due to our numbering of the vertices in $\Gamma$ vertex $v-1$ is the unique parent of vertex $v$. 
 But   the treeangle property of $C$ says: for all
 vertices $i,j,k$ with $P_{i,k} \subset P_{ij}$ it holds
 \beqo
 c_{i,j} = c_{i,k}c^{-1}_{k,k}c_{k,j}.
 \eeqo
 Now take $i = v$ and $k = v-1$. Then  for all $j = 1, \ldots, v-1$, i.e. $ j < v$ (we follow the paths from $v$ to the $j$) we have
 \beq \label{eq:first}
 c_{v,j} = c_{v,v-1}c^{-1}_{v-1,v-1}c_{v-1,j} \quad \mbox{for } \quad j < v.
 \eeq
 But next consider $i = v-1$ and $k = v$. Then for all $j > v$ (we follow the patches from $v-1$ to the $j$) we have
 \beq \label{eq:second}
 c_{v-1,j} = c_{v-1,v}c^{-1}_{v,v}c_{v,j} \quad \mbox{for } \quad j > v.
 \eeq
 Since $c_{v,v}c_{v-1,v-1} \neq 0$ we obtain from (\ref{eq:detequal})
 \beqo
 c_{v,v}^{-1}c_{v,v-1}c_{v-1,v} c_{v-1,v-1}^{-1}  = 1
 \eeqo
 or
 \beqo
 (c_{v,v}^{-1}c_{v-1,v})^{-1} = c_{v,v-1}c_{v-1,v-1}^{-1}. 
 \eeqo
 Thus, we get with (\ref{eq:second})
 \beqo
 c_{v,j} = c_{v,v-1}c_{v-1,v-1}^{-1}  c_{v-1,j}
 \eeqo
 also for $j > v$. For $j = v$ we  have due to (\ref{eq:detequal})
 \beqo
 c_{v,v} =  c_{v,v-1}  c_{v-1,v-1}^{-1}c_{v-1,v}.
  \eeqo
 Hence, column $v$ is just column $v-1$ multiplied by  $c_{v,v-1}c_{v-1,v-1}^{-1}$.
 Similarly, we obtain that row $v$ is just a multiple of row $v-1$.
\end{proof}

So now assume that the singular matrix $C$ has nonzero diagonal entries and  satisfies the treeangle property. Then  we have seen in the proof above that there  are certain rows  that are multiples of each other. However  the same holds for exactly  the same columns. This leads to the next  Theorem.  

Starting with a graph $\Gamma$  we define for two vertices $k$ and $j$ of $\Gamma$ the new graph $\Gamma[k,j]$, which is   the graph obtained from  $\Gamma$ by deleting the vertex $k$ and  the edge  $\{k,j\}$, but replacing  the edges $\{i,k\}$ for all $ i \in N(k)$ by new edges  $\{i,j\}$  for $i \neq j$. 

\begin{theorem} \label{theo:weg}
 Let $C$ be a matrix that satisfies the treeangle property with respect  to a tree $\Gamma$. Assume that the diagonal entries of $C$  are not zero. If there is a column $k$ and column $j$ of $C$ such column $j$  is a multiple of column $k$ and $\{k,j\} \in E(\Gamma)$ and the same  holds for the rows $k$ and $j$ (with a certain  multiple)   then   the matrix $C[k]$ obtained by deleting row and column $k$ of $C$ satisfies the treeangle property with respect to $\Gamma[k,j]$.
 \end{theorem}
 \begin{proof}
  We have $c_{t,k} = \delta c_{t,j}$ for some  $\delta \in \bR$ and all $t$.
  Hence  for a path $P_{il} = \{i,k,j,l\}$  we have
  \beqo
   c_{i,l} &  = &  c_{i,k}c_{k,k}^{-1}c_{k,j}c_{j,j}^{-1}c_{j,l} \\
   & = & \delta c_{i,j}\frac{1}{\delta} c_{j,j}^{-1}c_{j,l} \\
   & = & c_{i,j}c_{j,j}^{-1}c_{j,l}.
    \eeqo
    The same holds, if we consider the path $P_{l,i}$. 
\end{proof}

Next, let $\bf c_t$ be the columns of $C$, i.e. 
\beq
C = [\bf c_1, \ldots, \bf c_n]. 
\eeq
Then we build index sets $I_i$ consisting of indices, so that the related columns of $C$ are nonzero multiples of each other.


We  define $n_i$ as
 \[
  n_i = |I_i|,
 \]
the cardinality of $I_i$. Next let $s$ be the number of index sets
$I_i$ with $|I_i| = n_i > 1$. 
Moreover, we assume that $s$ is minimal, i.e.  columns of different index sets are linearly independent.  
Let  $m$ be the number of index sets
$I_i$ with $|I_i| = n_i = 1$. Thus  we have $s + m $ index sets (clusters).  
 
 Without lost of generality we can assume that  these  sets $I_i$ consist of consequent indices, i.e.
\beqo
I_i := \{r^{i}_1, r^{i}_2, \ldots r^{i}_{n_{i}} \} = \{r^{i}_1, r^{i}_1 + 1, \ldots r^{i}_1 + n_{i}-1 \}.
\eeqo
Moreover, we assume for convenience that the index sets with more than one element consist of indices that are less than the indices of the other index sets. 

Here it is important to note  that these assumptions (orderings) are  just for convenience. It is a permutation of rows and columns of $C$.  But of course this permutation does not effect the treeangle property. 

Thus   we have 

\beq
I_i := \left\{ j \in \{1, \ldots , n \}| {\bf c_j} = \alpha_j^i {\bf c}_{r^{i}_1} \ \mbox{for an } \ \alpha_j^i \in \bR  \right\}.
\eeq

The definition given above of $I_i$ also  lead to the definition of the $\alpha_j^i$.  Thus  we have
\beqo
{\bf c_{r_l}^i} = \alpha_l^i  {\bf c}_{r^{i}_1} \ \mbox{for} \ l = 2,\ldots,n_i \ \mbox{and all} \ i. 
\eeqo

From Theorem \ref{theo:gleich}  we know, that
if   column $k$ is a multiple of column $j$ in $C$, then the same holds  for exactly the same rows. However, the factor can be different.  

Thus, next let ${\bf \hat c_l}$ be the rows of $C$. 
In a similar manner,  we define 
scalars $\beta^{i}_l$ such that the rows ${\bf \hat c}_t$ of $C$ satisfy
\beqo
{\bf \hat c}_{r^{i}_l} = \beta^{i}_l  {\bf \hat c}_{r^{i}_1}.
\eeqo
For convenience we let
\beqo
\alpha^{i}_1 =  \beta^{i}_1 = 1 \quad \mbox{for all} \ i = 1, \ldots, s + m.
\eeqo

We also define the so-called reduced index set of $C$  as 
\beq  \label{def:reduced}
R(C) = \left\{ r_1^i \ | \ i = 1, \ldots, s+m \right\}.
\eeq

Next let $im(T)$ and $n(T)$ denote  the image and kernel (nullspace) of a matrix $T$. 
We need  vectors that  build the kernel  of $C$  and  $C^T$ in order to get vectors that build the image of $C$ and $C^T$, since it holds
\beqo
im(C)  =   n(C^T)^{\perp}  \quad \mbox{and} \quad 
im(C^T)  = n(C)^{\perp}.
\eeqo

So we consider  the kernel or nullspaces of $C$ and $C^T$.
We start  with $n(C^T)$. The dimension of  $n(C^T)$ is just 
\[
 p := \sum_{i=1}^s (n_i -1).
\]
We  create  a matrix $K \in \bR^{n,p}$  that spans the kernel of $C^T$. The numbering of the columns  of $K$ is the same  as the ordering  of  the indices in our sequence of index sets $I_i$. 
For each $ i = 1, \ldots, s$  we build $t = 1, \ldots, n_i -1$ columns ${\bf k}^{i,t}$ of $K$ such that
\beq
({\bf k}^{i,t})_{j} =  \frac{1}{\beta^{i}_j}, \quad  ({\bf k}^{i,t})_{j+1} = -  \frac{1}{\beta^{i}_{j+1}} \quad \mbox{for exactly one pair} \ j,j+1 \in I_i,
\eeq
all  the other entries of $K$ are zero. 
Thus each column of $K$ consists of two nonzero entries. 
Obviously, the columns of $K$  span  the kernel (null-space)  of $C^ T$, i.e.
\[
 C^TK = 0.
\]

Vectors in the image of $C$ must be orthogonal to the vectors in kernel of $C^T$. Thus  we need  to find vectors or a matrix $V$ that is orthogonal to $K$.

We build  the matrix $V$ such that the numbering of the columns  of $V$ is the same  as the ordering  of  the indices in our sequence of index sets $I_i$. 
We define for $i = 1, \ldots, s+m$ the columns ${\bf v}^i$ of $V$ by 
\beq \label{eq:V}
({\bf v}^{i})_{j}
= \frac{\beta^{i}_{j}}{\sum_{t=1}^{n_i}(\beta^{i}_{t}\beta^{i}_t)}
\ \mbox{if} \ j \in I_i,
\eeq
all  the other entries of $V$ are zero.
Thus  we have
\[
 V^TK = 0,
\]
hence, the columns of $V$ span the image of $C$. 

Next   we consider  the kernel of $C$, i.e. $n(C)$. But as seen above the index sets $I_i$ give the  indices whose rows and columns are a multiple of each other. So we 
 proceed as above  with the same index sets.  We  define a matrix $\widetilde K \in \bR^{n,p}$.
For each $ i = 1, \ldots, s$  we build $t = 1, \ldots, n_i -1$ columns ${\bf \tilde k}^{i,t}$ of $\widetilde K$ such that
\beq
({\bf \tilde k}^{i,t})_{j} =  \frac{1}{\alpha^{i}_j}, \quad  ({\bf \tilde k}^{i,t})_{j+1} = -  \frac{1}{\alpha^{i}_{j+1}} \quad \mbox{for exactly one pair} \ j,j+1 \in I_i,
\eeq
all  the other entries of $\widetilde K$ are zero. 
Thus each column of $\widetilde K$ consists of two nonzero entries. 
Obviously, the columns of $\widetilde K$  span  the kernel (null-space)  of $C$.

Vectors in the image of $C^T$ must be orthogonal to the vectors in kernel of $C$. Thus  we need  to find vectors or a matrix $\widetilde V$ that is orthogonal to $\widetilde K$.

We build  the matrix $\widetilde V$ such that the numbering of the columns  of $\widetilde V$ is the same  as the ordering  of  the indices in our sequence of index sets $I_i$. 
We define for $i = 1, \ldots, s+m$ the columns ${\bf \tilde v}^i$ of $\widetilde V$ by 
\beq \label{eq:Vtilde}
({\bf \tilde v}^{i})_{j}
= \frac{\alpha^{i}_{j}}{\sum_{t=1}^{n_i}(\alpha^{i}_{t}\alpha^{i}_t)}
\ \mbox{if} \ j \in I_i,
\eeq
all  the other entries of $\widetilde V$ are zero.
Thus  we have
\[
 \widetilde V^T  \widetilde K = 0,
\]
hence, the columns of $\widetilde V$ span the image of $C^T$, i.e. $im(C^T)$.

We then obtain


\begin{proposition} \label{lem:AVVT}
Let $C$ be a matrix with nonzero diagonal entries that satisfies the treeangle property.  Let $V$ and $\widetilde V$ be defined as above. Then it holds
\[
V(V^TV)^{-1}V^TC = C \quad \mbox{and} \quad C \widetilde V      (\widetilde V^T\widetilde V)^{-1}\widetilde V^T = C.
\]
\end{proposition}
\begin{proof}
The statement follows immediately since  
$V(VV)^{-1}V^T$ is the orthogonal projection on $im(C)$ and 
$\widetilde V (\widetilde V^T\widetilde V)^{-1}\widetilde V^T$ is the orthogonal projection on $im(C^T)$. 
In detail, let $e_i$  be the $i-th$ canonical basis  vector. Then 
$Ce_i$ is  the $i-th$ column of $C$. But $Ce_i$ is also in the image of $C$. Thus there  exists a vector $w$, such that  $Ce_i = Vw$. Hence
\[
V(V^TV)^{-1}V^TCe_i =   V(V^TV)^{-1}V^TVw = Vw  = Ce_i.
\]
The other statement follows in the same way.
\end{proof}

Next we define  
\beq \label{def:tildeA}
 \widetilde C = V^T C \widetilde V  \in \bR^{s+m,s+m}.
\eeq
The   construction of $V$ and $ \widetilde V$  and the special structure of the singular $C$ lead to the following Theorem.
\begin{theorem} \label{lem:wtC-reduced}
 Let $C$ be a singular matrix with nonzero diagonal entries that satisfies the treeangle property.  Let $V$ and $ \widetilde V$ be defined as above. Then
\[
\widetilde C = V^T C \widetilde V \quad \mbox{is a non-singular matrix that satisfies the treeangle property.} 
\]
\end{theorem}
\begin{proof}
 The statement follows directly from the definition of $\widetilde  V$ and $V$  and Theorem  \ref{theo:weg}. Note that in $C$ no rows or columns are a multiple of each other, thus
 $\widetilde C$ is non-singular. 
\end{proof}

Note that $\widetilde C$ is the principal submatrix of $C$ which results by deleting $n_i-1$ rows and columns for each index set  $I_i$.

We can now give the Moore-Penrose inverse of $C$.

\begin{theorem} \label{theo:main1}
 Let $C$ be a singular matrix with nonzero diagonal entries that satisfies the treeangle property. Let $V$ and $ \widetilde V$ be defined as above. Then
\[
 C^+ = \widetilde V(V^TC\widetilde V)^{-1}V^T.
\]
\end{theorem}
\begin{proof}
 The proof follows from the special structure of $C$ and the construction of $V$  and $\widetilde V$. But  here  we also check the Moore-Penrose equations, see \cite{BenG03, CamM09, KirN13}:
\beqo
A^+AA^+ &  =  &  A^+ \\
AA^+ A  & =  & A \\
(A^+ A)^T & = &  A^+A \\
(AA^+)^T & =  & AA^+.
\eeqo
We have
\beqo
C^+CC^+ & = & \widetilde V(V^TC\widetilde V)^{-1}V^TC \widetilde V(V^TC\widetilde V)^{-1}V^T \\
& = &   \widetilde V(V^TC\widetilde V)^{-1}V^T \\
& = & C^+.
\eeqo
Next we get with Lemma  \ref{lem:wtC-reduced}
\beqo
C C^+ C & = & C \widetilde V      (\widetilde V^T\widetilde V)^{-1}\widetilde V^T( C^+ ) C \widetilde V      (\widetilde V^T\widetilde V)^{-1}\widetilde V^T 
\\
& = &  C \widetilde V      (\widetilde V^T\widetilde V)^{-1}\widetilde V^T (\widetilde V (V^TC\widetilde V)^{-1}V^T ) C \widetilde V      (\widetilde V^T\widetilde V)^{-1}\widetilde V^T   \\
& = &  C \widetilde V (\widetilde V^T\widetilde V)^{-1}\widetilde V^T   \\
& = & C.
\eeqo
Moreover, 
\beqo
CC^+ & = & V(V^TV)^{-1}V^TC \widetilde V(V^TC\widetilde V)^{-1}V^T \\
& = & V(V^TV)^{-1}V^T \\
& = & (CC^+)^T.
\eeqo
Finally
\beqo
C^+C & = & \widetilde V(V^TC\widetilde V)^{-1}V^T C \widetilde V      (\widetilde V^T\widetilde V)^{-1}\widetilde V^T \\
& = & \widetilde V(\widetilde V^T\widetilde V)^{-1}\widetilde V^T \\
& = & (C^+C)^T,
\eeqo
which completes the proof. 
\end{proof}

So we established the Moore-Penrose inverse of any singular matrix $C$ with nonzero diagonal entries that satisfies the treeangle property.  Note that
(\ref{formula-inv})  gives the exact formula for $(V^TC\widetilde V)^{-1}$, which is just  a principal submatrix of $C$. The submatrix is build by the row and column indices  given in $R(C)$, see (\ref{def:reduced}).   
But   the multiplication with 
$\widetilde V$ and $V^T$ is also very simple  due to the structure of these matrices.   Hence, we established  a simple formula for the Moore-Penrose inverse of matrix $C$ with nonzero diagonal entries that satisfies the treeangle property.

Next,  have a look at the graph of the Moore-Penrose inverse. 
We know that the graph of the inverse of a non-singular matrix with treeangle property with respect to a tree $\Gamma$, is the tree itself.  Nevertheless, for the Moore-Penrose inverse of a singular matrix with treeangle property we obtain some more edges in $\Gamma$. Conseqently, the  new graph is not a tree anymore.

For convenience again, we multiply $C^+$ from the left and right with non-singular diagonal  matrices. We  define the diagonal matrices  $\widetilde D$  and $D$ such that in
\beqo
\widetilde W & :=  & \widetilde D \widetilde V \\
W & :=  &  D V
\eeqo
the entries in $\widetilde V$ and $V$, which are different  from zero, are now ones in $\widetilde W$  and $W$. 

Obviously the graphs of $C^+$ and $\widetilde D C^+ D$ are the same. Then consider 
\beqo
G(\widetilde D C^+ D) = G(\widetilde W (V^TC\widetilde V)^{-1}W^T). 
\eeqo

If we compare $G(C)$  with $G(C^+)$ we have to consider three  cases (situations). 

For the first case consider the multiplication $(V^TC\widetilde V)^{-1}$ with  $\widetilde W$ and $W$.
The matrix $\widetilde W$ duplicates the row  $j$ of  $ (V^TC\widetilde V)^{-1}$ if $j \in I_i$ and $|I_i| = n_i > 1$. This occurs for all index sets with more than one element. 
Similarly, the matrix  $W^T$ duplicates the columns of $(V^TC\widetilde V)^{-1}$ with the same index $j$. 
Thus, if we assume that  there  is no zero diagonal entry in $ (V^TC\widetilde V)^{-1}$, then we have for each index set $I_i$, edges from each vertex in  $I_i$  to any vertex in the neighborhood set $N(I_i)$ of $I_i$, see (\ref{def:ni}).

Second case. If there is a vertex between two index sets $I_i$ and $I_j$ then there  are  new edges between all vertices of both index sets.

Third case. If some diagonal entries of $ (V^TC\widetilde V)^{-1}$ are zero, then the graph of $C$ has edges which are no edges in the graph of $C^+$. Thus the edge set is reduced.     

In the following we describe the set of new edges and reduced edges more preciously. 
We need to have the following notation. For all index sets $I_i$  we define the neighborhood set by 
\beq \label{def:ni}
N(I_i)  & =  & \{ s \notin I_i \ | \ \mbox{there is an} \ r \in I_i \ \mbox{such that}  \ \{s,r\} \in E(\Gamma)\} \\ \nonumber 
& = & \bigcup_{j \in I_i} N(j) - I_i. 
\eeq

We  say 
index set $I_i$ is connected to index set $I_j$, i.e. $I_i \leftrightarrow I_j$, for $i \neq j$, if there is an $r \in I_i$ and an $s \in I_j$ with $\{r,s\} \in E(\Gamma)$.

We  also need  the following sets for $i = 1, \ldots, s$ 
\beqo
NE(i)  :=  \left\{ \{r,s\} | r \in I_i, |I_i| > 1, s \in N(I_i) \right\}.
\eeqo
Moreover, if there is a vertex between two index sets $I_i$ and $I_j$ then there  are  new edges between all vertices of the both index sets. 

Then let
\beq
NE(i,j) &  :=  & \left\{ \{r,s\} | r \in I_i, s \in I_j, for  \ |I_i| > 1, |I_j| > 1, \ and \ I_i \leftrightarrow I_j \right\}.
\eeq 

The set of all possible new edges in $G(C^+)$ compared to $G(C)$ is then  given by 
\beq \label{def:newedge}
NE(C) = \bigcup_{i = 1, \ldots, s} NE(i) \ + \bigcup_{i,j = 1, \ldots, s }NE(i,j).
\eeq

But some  diagonal  entries of  $(V^TC\widetilde V)^{-1}$  can be zero, then the set of edges in $\Gamma $ is reduced. 

The row and column  indices of $(V^TC\widetilde V)^{-1}$ are listed in the set $  R(C)$ defined in (\ref{def:reduced}). With formula $(\ref{formula-inv})$  we can build the inverse of $(V^TC\widetilde V)^{-1}$, namely 

\beqo \label{formula-inv-red}
((V^TC\widetilde V)^{-1})_{p,q} = \left\{ \begin{array}{ll}
-\frac{c_{p,q}}{d_{pq}} & p \neq q, (p,q) \in R(C),\\
\frac{c_{k,k}}{d_{pq}} & p = q, deg(p) = 1, (p,k) \in R(C),\\
\frac{1}{c_{p,p}}( 1 + \sum_{k \in N(I_p)} \frac{c_{p,k}c_{k,p}}{d_{pk}} & p = q, deg(p) \geq 2,\\
0 &  otherwise,
\end{array} \right.
\eeqo

where
\begin{equation} 
d_{pq} := c_{p,p}c_{q,q} -  c_{p,q}c_{q,p} \neq 0.\end{equation}

Next  define for $t \in R(C)$ with $|N(I_t)| \geq 2$ 
\beqo
d(t) = 1 + \sum_{k \in N(I_t)} \frac{c_{t,k}c_{k,t}}{d_{tk}} 
\eeqo
and define  for these indices $t$ with  $d(t) = 0$ 
\beq \label{def:rededges}
RE(t)  = \left\{ \{r,s\} | r,s \in I_t, |I_t| > 2, t \in R(C),  d(t) = 0,   r \neq s \right\}
\eeq
and 
\beq \label{def:re}
RE(C) = \bigcup_{t \in R(C)} RE(t). 
\eeq
We then obtain

\begin{theorem} \label{theo:edges}
 Let $C$ be a singular matrix with nonzero 
 diagonal entries  that satisfies the treeangle property with respect to a given tree $\Gamma$.   Then  the edge set $E(G(C^+))$  or the graph $G(C^+)$ of $C^+$ is given by  the edge set
\[
E(G(C^+))  = E(G(C))  \ +  \ NE(C) \ -  \ RE(C), 
\]
where  $NE(C)$  and  $RE(C)$  are  defined in  
$(\ref{def:newedge})$ and $(\ref{def:re})$. 
\end{theorem}
\begin{proof}
 The proof follows  easily from the arguments above. 
\end{proof}

\section{Example}
We  consider  the $9 \times 9$ matrix $C$ given by
\beqo
C = \left[ \begin{array}{rrrrrrrrr}
      1 & 2 & 2 & -2 & 1 & 1 & -1 & 2 & 2 \\
      2 & 12 & 12 & -12 & 6 & 6 & -6 & 12 & 12 \\
      2 & 12 & 12 & -12  & 6  & 6 & -6 & 12 &  12 \\
     -2 & -12 & -12 & 16  & -6 & -6 & 6  & -12 & -12 \\
      1 & 6  & 6  & -6 & 4  & 3  & -3 &  6   & 6 \\
      1 & 6 & 6  & -6  & 3  & 4  & -4  &  8  & 8  \\
     -1 & -6  & -6  & 6  &  -3 & -4  & 4  &  -8  & -8  \\
      2 & 12  & 12  & -12  & 6 & 8 & -8  & 24  & 16 \\
      2 & 12  & 12  & -12  & 6 & 8 & -8  & 16  &     24
   \end{array}  \right].
   \eeqo
   
\begin{figure}[H]
  \centering
  \resizebox{0.6\textwidth}{!}{%
  \begin{tikzpicture}[
      knoten/.style={circle, fill=black, inner sep=0pt, minimum size=5pt},
      baum/.style={black, very thick},
      rot/.style={red, thin},
      blau/.style={blue, thin}
    ]
    \coordinate (1) at (3.5, 5.2);
    \coordinate (2) at (3.5, 4.0);
    \coordinate (4) at (1.9, 4.0);
    \coordinate (3) at (2.3, 2.6);
    \coordinate (6) at (4.6, 2.6);
    \coordinate (5) at (2.6, 1.1);
    \coordinate (7) at (3.9, 1.1);
    \coordinate (8) at (5.0, 1.1);
    \coordinate (9) at (6.3, 0.0);



    \draw[baum] (1) -- (2)
                (2) -- (3)  (2) -- (6)
                (3) -- (4)  (3) -- (5)
                (6) -- (7)  (6) -- (8)  (6) -- (9);

    \node[knoten, label=right:$1$]       at (1) {};
    \node[knoten, label=right:$2$]       at (2) {};
    \node[knoten, label=above:$4$]       at (4) {};
    \node[knoten, label=left:$3$]        at (3) {};
    \node[knoten, label=above right:$6$] at (6) {};
    \node[knoten, label=left:$5$]        at (5) {};
    \node[knoten, label=below left:$7$]  at (7) {};
    \node[knoten, label=above left:$8$]  at (8) {};
    \node[knoten, label=right:$9$]       at (9) {};
  \end{tikzpicture}%
  }
  \caption{$C$ satisfies the treeangle property w.r.t. the tree $\Gamma$.}
  \label{fig:graph2}
\end{figure}
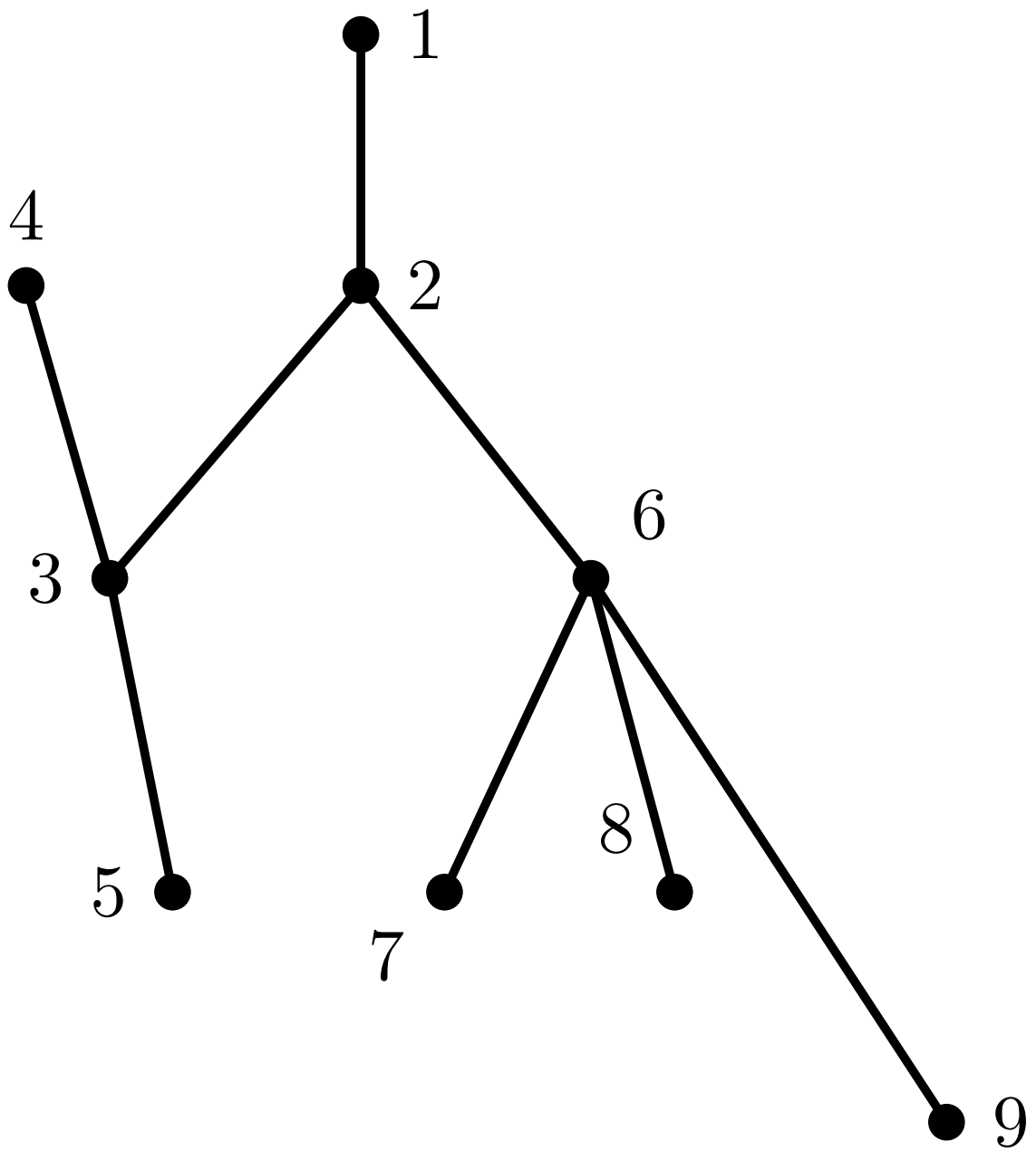

   The  matrix $C$ satisfies the treeangle property with respect to the tree $\Gamma$ given in Figure \ref{fig:graph2}. Here  we have  two index sets with more than one entry. They are $I_2 = \{2, 3 \}$  and $I_5 = \{6, 7 \}$, 
    since row (column) 2 and 3 of $C$ are the same  and since row (column) 6 in $C$ is minus row (column) 7. The other  edge  sets  are just $I_1 = \{1 \}, I_3 = \{4\}, I_4 =\{5\}, I_6 = \{8\}, I_7 =\{9\}. $´
   
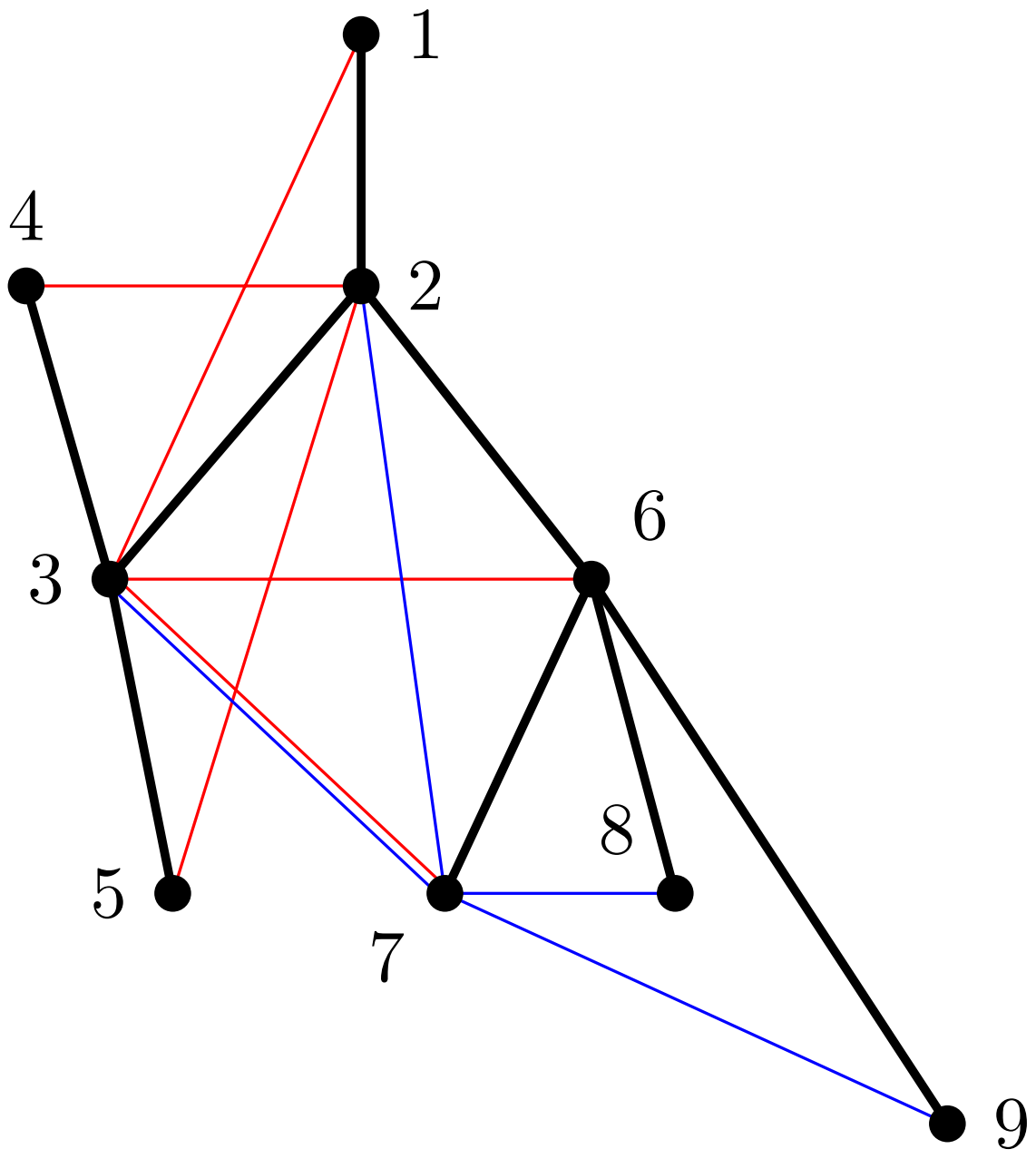
\begin{figure}[H]
  \centering
  \resizebox{0.6\textwidth}{!}{%
  \begin{tikzpicture}[
      knoten/.style={circle, fill=black, inner sep=0pt, minimum size=5pt},
      baum/.style={black, very thick},
      rot/.style={red, thin},
      blau/.style={blue, thin}
    ]
    \coordinate (1) at (3.5, 5.2);
    \coordinate (2) at (3.5, 4.0);
    \coordinate (4) at (1.9, 4.0);
    \coordinate (3) at (2.3, 2.6);
    \coordinate (6) at (4.6, 2.6);
    \coordinate (5) at (2.6, 1.1);
    \coordinate (7) at (3.9, 1.1);
    \coordinate (8) at (5.0, 1.1);
    \coordinate (9) at (6.3, 0.0);

    \draw[rot] (1) -- (3)  (2) -- (4)  (2) -- (5)  (3) -- (6);
    \draw[rot, transform canvas={yshift=1pt}] (3) -- (7);

    \draw[blau] (2) -- (7)  (7) -- (8)  (7) -- (9);
    \draw[blau, transform canvas={yshift=-1pt}] (3) -- (7);

    \draw[baum] (1) -- (2)
                (2) -- (3)  (2) -- (6)
                (3) -- (4)  (3) -- (5)
                (6) -- (7)  (6) -- (8)  (6) -- (9);

    \node[knoten, label=right:$1$]       at (1) {};
    \node[knoten, label=right:$2$]       at (2) {};
    \node[knoten, label=above:$4$]       at (4) {};
    \node[knoten, label=left:$3$]        at (3) {};
    \node[knoten, label=above right:$6$] at (6) {};
    \node[knoten, label=left:$5$]        at (5) {};
    \node[knoten, label=below left:$7$]  at (7) {};
    \node[knoten, label=above left:$8$]  at (8) {};
    \node[knoten, label=right:$9$]       at (9) {};
  \end{tikzpicture}%
  }
  \caption{Tree of the Moore-Penrose inverse of $A$.}
  \label{fig:graph}
\end{figure}

The Moore-Penrose inverse $C^+$ of $C$  is  given below. Clearly, $C^+$ is not acyclic. We obtain additional edges in $\Gamma(C^+)$ compared to $\Gamma(C)$ as indicated in Theorem \ref{theo:edges}. The graph  $\Gamma(C^+)$  is given in Figure \ref{fig:graph}. 
\beqo
C^+ = \left[ \begin{array}{rrrrrrrrr}
 1.5 & -0.125 & -0.1250 & 0 &  0 & 0 & 0 & 0 & 0 \\
 -0.1250 & 0.2187  & 0.2187 & 0.1250 & -0.2500  & -0.1250 & 0.1250 &  &  \\ -0.1250 & 0.2188  & 0.2188 & 0.1250 & -0.2500 & -0.1250 & 0.1250 & 0 & 0 \\
0 & 0.1250  & 0.1250  & 0.2500  & 0 & 0 & 0 & 0  & 0 \\
0 & -0.2500 & -0.2500  & 0 & 1 & 0 & 0 & 0 & 0 \\
0 & -0.1250  & -0.1250 & 0  & 0 & 0.5000 & -0.5000  & -0.1250 & -0.1250 \\
0 &  0.1250  & 0.1250 & 0 & 0 & -0.5000  & 0.5000  & 0.1250  & 0.1250  \\
0 &  0 & 0 & 0 & 0  & -0.1250 & 0.1250 & 0.1250   & 0 \\
0 & 0 & 0 & 0  &  0      & -0.1250 & 0.1250  &  &     0.1250
\end{array} \right]. 
\eeqo

In $\Gamma(C^+)$  we have additional edges.
The neighborhood set of  $I_2= \{2,3 \}$  is $N(I_2) = \{1, 4, 5, 6 \}$. 
The neighborhood set of $I_5= \{6,7 \}$ is $N(I_5) = \{2, 8, 9 \}$. We then have the additional red  edges  related to  $N(I_2)$.  The new red  edges are $(3,1), (3,6),  (2,4), (2,5)$. The additional blue edges $(7,8), (7,9)$ are related to $N(I_5)$ and appear since the row (column) 6 in $C$ is minus row (column) 7. The new edge $(3,7)$ appears since the edges sets $I_2$ and $I_5$ are connected.  There is an  edge between vertices of $I_2$ and $I_5$, namely $(2,6)$.


\bibliographystyle{vancouver}
\bibliography{acyclic.bib}

 \end{document}